\documentclass[12pt]{article}
\usepackage[a4paper, margin=2.5cm]{geometry}
\usepackage{amsmath, amsthm, amssymb, mathtools}

\title{A Counterexample to a Smoothness Problem for Sums of Ridge Functions}
\author{Rashid A. Aliev}
\date{}

\numberwithin{equation}{section}
\newtheorem{theorem}{Theorem}[section]

\newtheorem{lemma}{Lemma}[section]

\begin{document}
\maketitle

\begin{center}
\small
{Baku State University, Baku, Azerbaijan}\\
\vspace{1mm}
{Azerbaijan State Oil and Industry University, Baku, Azerbaijan}\\
\vspace{1mm}
{Institute of Mathematics and Mechanics, Baku, Azerbaijan}\\
\vspace{1mm}
{Center for Mathematics and its Applications, Khazar University, Baku, Azerbaijan}\\
\vspace{2mm}
\textit{E-mail:} \texttt{aliyevrashid@mail.ru}
\end{center}

\vspace{4mm}

\begin{abstract}
We construct an explicit counterexample showing that a multivariate polynomial representable as a sum of arbitrary  ridge functions along given directions need not admit a representation as a sum of smooth ridge functions along those same directions. In $\mathbb{R}^{3}$, taking seven distinct real numbers $t_{1},\ldots,t_{7}$ algebraically independent over $\mathbb{Q}$ and directions $a^{k}=(1,t_{k},t_{k}^{2})$ ($k=1,\ldots,7$) on a quadratic cone, we show that the quadratic polynomial $P(x)=x_{2}^{2}$ can be represented as $\sum_{k=1}^{7} h_{k}(a^{k}\cdot x)$ via a $\mathbb{Q}$-derivation $D$ satisfying $D(t_{k})=1/t_{k}$ and Lagrange weights, whereas no smooth profiles $g_{k}\in C^{1}(\mathbb{R})$ can yield such a representation. This demonstrates that the polynomial remainder in the decomposition of smooth ridge sums up to a polynomial cannot in general be eliminated, resolving the smoothness problem posed by Buhmann and Pinkus and by Pinkus in the negative.
\end{abstract}



\section{Introduction}

A multivariate function $F:\mathbb{R}^{d}\to\mathbb{R}$ is called a \emph{ridge function} if it is constant along all hyperplanes orthogonal to a given nonzero vector $a=(a_{1},\ldots,a_{d})\in\mathbb{R}^{d}\setminus\{0\}$; equivalently, it can be expressed as
\[
F(x)=f(a\cdot x)=f(a_{1}x_{1}+\cdots+a_{d}x_{d}),\qquad x=(x_{1},\ldots,x_{d})\in\mathbb{R}^{d},
\]
for some univariate profile $f:\mathbb{R}\to\mathbb{R}$. Because of their directional structure, ridge functions serve as fundamental building blocks across numerous mathematical and applied disciplines. In computerized tomography, they support Radon-type reconstruction algorithms from lower-dimensional projections \cite{24,25,29,32,33}; in statistics, they form the basis of projection pursuit and regression models \cite{9,13,15,20}; and in high-dimensional data analysis and artificial neural networks, they provide effective representations for mitigating the curse of dimensionality \cite{10,12,21,23,30,31,34}. Within modern approximation theory, sums of ridge functions are widely studied as flexible tools for approximating multivariate functions \cite{16,17,18,26}. Comprehensive treatments of the theory can be found in the monographs by Pinkus \cite{36} and Ismailov \cite{22}.

A central theme in the theory of ridge functions is characterizing when a given multivariate function $F:\mathbb{R}^{d}\to\mathbb{R}$ decomposes into a finite sum
\begin{equation}\label{eq:ridge-sum}
F(x)=\sum_{k=1}^{m}f_{k}(a^{k}\cdot x),
\end{equation}
where $a^{1},\ldots,a^{m}\in\mathbb{R}^{d}$ are fixed pairwise linearly independent directions and $f_{1},\ldots,f_{m}:\mathbb{R}\to\mathbb{R}$ are arbitrary univariate functions. When $d=2$ and $F\in C^{m}(\mathbb{R}^{2})$, representability in the form $F(x,y)=\sum_{k=1}^{m}f_{k}(a_{k}x+b_{k}y)$ is completely governed by the annihilation of a directional differential operator, namely
\[
\prod_{k=1}^{m}\left(b_{k}\frac{\partial}{\partial x}-a_{k}\frac{\partial}{\partial y}\right)F=0.
\]
In higher dimensions ($d\ge 3$), however, a polynomial obstruction naturally emerges, as established by Diaconis and Shahshahani \cite{11}.

\begin{theorem}[P. Diaconis, M. Shahshahani \cite{11}]
Let $a^{k}\in\mathbb{R}^{d}$, $k=1,\ldots,m$, be pairwise linearly independent vectors in $\mathbb{R}^{d}$. Denote by $H^{k}$, $k=1,\ldots,m$, the hyperplane $\{c\in\mathbb{R}^{d} : c\cdot a^{k}=0\}$. Then a function $F\in C^{m}(\mathbb{R}^{d})$ can be represented in the form
\[
F(x)=\sum_{k=1}^{m}f_{k}(a^{k}\cdot x)+P(x),
\]
where $f_{k}\in C^{m}(\mathbb{R})$, $k=1,\ldots,m$, and $P(x)$ is a polynomial of degree less than $m$, if and only if
\[
\prod_{k=1}^{m}\sum_{s=1}^{d}c_{s}^{k}\frac{\partial F}{\partial x_{s}}=0
\]
for all vectors $c^{k}=(c_{1}^{k},\ldots,c_{d}^{k})\in H^{k}$, $k=1,\ldots,m$.
\end{theorem}

Closely tied to representability is the \emph{smoothness problem}: if $F$ in \eqref{eq:ridge-sum} belongs to $C^{s}(\mathbb{R}^{d})$ for some $s\ge 0$ (where $C^{0}(\mathbb{R}^{d})=C(\mathbb{R}^{d})$), must the individual univariate components $f_{k}$ inherit the smoothness of $F$? For $m\le 2$, elementary linear substitutions show that $f_{k}\in C^{s}(\mathbb{R})$ automatically \cite{8}. Once $m\ge 3$, however, this inheritance breaks down entirely due to pathological (``wild'') solutions of the Cauchy functional equation
\[
h(u+v)=h(u)+h(v),\qquad u,v\in\mathbb{R}.
\]
Using a Hamel basis of $\mathbb{R}$ over $\mathbb{Q}$, one can construct additive functions $h_{1}$ that are nowhere continuous, nowhere monotone, and unbounded on every set of positive Lebesgue measure \cite{1}. Any such function produces the nontrivial decomposition
\begin{equation}\label{eq:cauchy-zero}
0=h_{1}(x)+h_{1}(y)-h_{1}(x+y),
\end{equation}
expressing the identically zero function as a sum of three highly irregular bivariate ridge functions along $(1,0)$, $(0,1)$, and $(1,1)$.

To prevent such pathologies, regularity assumptions on the components $f_{k}$ are typically imposed. Buhmann and Pinkus \cite{8} proved that if $F\in C^{s}(\mathbb{R}^{d})$ with $s\ge m-1$ and each $f_{k}\in L_{\mathrm{loc}}^{1}(\mathbb{R})$, then $f_{k}\in C^{s}(\mathbb{R})$ for all $k=1,\ldots,m$. Pinkus \cite{35} subsequently extended this conclusion to arbitrary $s\in\mathbb{Z}_{+}$ under substantially weaker regularity hypotheses on $f_{k}$.

This naturally raises a deeper existential question posed by Buhmann and Pinkus \cite[p.~109]{8} and Pinkus \cite[p.~14]{36}: even when the given components $f_{k}$ in \eqref{eq:ridge-sum} are irregular, does the smoothness $F\in C^{s}(\mathbb{R}^{d})$ at least guarantee the existence of \emph{other} smooth profiles $g_{k}\in C^{s}(\mathbb{R})$ ($k=1,\ldots,m$) such that
\begin{equation}\label{eq:pinkus-smooth}
F(x)=\sum_{k=1}^{m}g_{k}(a^{k}\cdot x)?
\end{equation}

Following several partial results under geometric restrictions on the directions \cite{3,4,5,28}, this problem was resolved \emph{up to polynomial} via two distinct methodologies: first through higher-order difference properties and polynomial functions \cite{6}, and later through generalized directional derivatives and Sobolev regularity in the framework of distributions \cite{7}. Both approaches establish that whenever $F\in C^{s}(\mathbb{R}^{d})$ satisfies \eqref{eq:ridge-sum}, there exist functions $g_{k}\in C^{s}(\mathbb{R})$ ($k=1,\ldots,m$) and a multivariate polynomial $P_{m-1}$ of degree at most $m-1$ such that
\begin{equation}\label{eq:up-to-poly}
F(x)=\sum_{k=1}^{m}g_{k}(a^{k}\cdot x)+P_{m-1}(x).
\end{equation}

Comparing \eqref{eq:pinkus-smooth} and \eqref{eq:up-to-poly} shows that \eqref{eq:pinkus-smooth} holds unconditionally if and only if every multivariate polynomial $P$ of degree at most $m-1$ admitting a decomposition $P(x)=\sum_{k=1}^{m}h_{k}(a^{k}\cdot x)$ with arbitrary univariate functions $h_{k}$ can also be written as $P(x)=\sum_{k=1}^{m}g_{k}(a^{k}\cdot x)$ with smooth profiles $g_{k}\in C^{s}(\mathbb{R})$. Moreover, whenever such a smooth (or even continuous) representation exists for a polynomial $P$ of degree at most $m-1$, applying directional differential operators $\prod_{j\ne k}\partial_{b^{j}}$ with $b^{j}\perp a^{j}$ and $b^{j}\cdot a^{k}\ne 0$ (in the sense of distributions) yields $g_{k}^{(m)}\equiv 0$, so each $g_{k}$ is necessarily a univariate polynomial of degree at most $m-1$ (see, e.g., \cite{7,11,36}). Thus, the smoothness problem reduces entirely to determining whether every polynomial representable as a sum of arbitrary ridge functions along $a^{1},\ldots,a^{m}$ lies in the linear span of ridge polynomials along the same directions.

The primary objective of the present paper is to answer this question in the negative by constructing an explicit counterexample. Consequently, we prove that the polynomial term $P_{m-1}(x)$ in \eqref{eq:up-to-poly} cannot, in general, be eliminated, and thereby resolve the open problem posed by Buhmann and Pinkus \cite[p.~109]{8} and Pinkus \cite[p.~14]{36} in the negative---demonstrating that a smooth function representable as a sum of arbitrarily behaved ridge functions need not admit a representation as a sum of smooth ridge functions along the same directions.

\section{Additive Functions, Hamel Bases, Transcendence Bases, and $\mathbb{Q}$-Derivations}

To prepare for the counterexample in the next section, we recall basic properties of additive functions, Hamel bases, and transcendence bases, and establish an existence lemma for $\mathbb{Q}$-derivations prescribed on algebraically independent real numbers.

A function $h:\mathbb{R}\to\mathbb{R}$ is called \emph{additive} if it satisfies the Cauchy functional equation
\[
h(u+v) = h(u) + h(v) \qquad \text{for all } u,v\in\mathbb{R}.
\]
More generally, for an integer $p\ge 2$, a map $F:\mathbb{R}^{p}\to\mathbb{R}$ is called \emph{$p$-additive} (or \emph{biadditive} when $p=2$) if it is additive in each argument separately: for every $j\in\{1,\ldots,p\}$ and all $u_{1},\ldots,u_{p},v_{j}\in\mathbb{R}$,
\[
F(u_{1},\ldots,u_{j}+v_{j},\ldots,u_{p}) = F(u_{1},\ldots,u_{p}) + F(u_{1},\ldots,u_{j-1},v_{j},u_{j+1},\ldots,u_{p}).
\]
If $F$ is symmetric with respect to permutations of its variables, it is called \emph{symmetric $p$-additive}, and the univariate function $\varphi(u):=F(u,\ldots,u)$ is its \emph{diagonalization}.

Every additive function $h:\mathbb{R}\to\mathbb{R}$ is $\mathbb{Q}$-linear, so $h(ru)=r\,h(u)$ for all $r\in\mathbb{Q}$ and $u\in\mathbb{R}$. Under mild regularity hypotheses, such as continuity at a point, monotonicity, or boundedness on a set of positive Lebesgue measure - every additive function is necessarily linear, i.e., $h(u)=cu$ with $c=h(1)\in\mathbb{R}$ \cite{1,Kuczma}. Similarly, every symmetric $p$-additive function is a symmetric $p$-linear form over $\mathbb{Q}$; when continuous in each variable, its diagonalization is a homogeneous monomial $cu^{p}$. Without regularity assumptions, the diagonalization of a symmetric $p$-additive function is a homogeneous polynomial function of order $p$ (see, e.g., \cite{6}). Note also that for any additive function $h:\mathbb{R}\to\mathbb{R}$, the product
\[
F(u_{1},\ldots,u_{p}) := h(u_{1})\cdots h(u_{p})
\]
defines a symmetric $p$-additive function without requiring any derivation property.

Viewing $\mathbb{R}$ as a vector space over $\mathbb{Q}$, there exists a \emph{Hamel basis} $\mathcal{H}\subset\mathbb{R}$ such that every $x\in\mathbb{R}$ has a unique finite expansion
\[
x = \sum_{e\in\mathcal{H}} q_{e}(x)\,e, \qquad q_{e}(x)\in\mathbb{Q},
\]
with only finitely many nonzero coefficients $q_{e}(x)$. Assigning arbitrary real values $c_{e}\in\mathbb{R}$ to $e\in\mathcal{H}$ and setting $h(x):=\sum_{e\in\mathcal{H}} q_{e}(x)\,c_{e}$ yields an additive function. Whenever $c_{e}/e$ is not constant over $\mathcal{H}$, the function $h$ is ``wild''; it is nowhere continuous, nowhere monotone, and unbounded on every set of positive measure \cite{1}.

An additive map $D:\mathbb{R}\to\mathbb{R}$ is called a \emph{$\mathbb{Q}$-derivation} if it satisfies the Leibniz rule
\[
D(uv) = u\,D(v) + v\,D(u) \qquad \text{for all } u,v\in\mathbb{R}.
\]
Since $D(1)=D(1\cdot 1)=2D(1)$, we have $D(1)=0$, and therefore $D(r)=0$ for all $r\in\mathbb{Q}$. More generally, \emph{$D$ vanishes at every real number $\alpha$ algebraic over $\mathbb{Q}$}: if $P(t)=\sum_{j=0}^{n}c_{j}t^{j}\in\mathbb{Q}[t]$ ($\deg P = n \ge 1$) is the minimal polynomial of $\alpha$ over $\mathbb{Q}$, then additivity, $D(c_{j})=0$, and the Leibniz rule give
\[
0 = D(P(\alpha)) = \sum_{j=1}^{n} c_{j}j\alpha^{j-1}D(\alpha) = P'(\alpha)\,D(\alpha).
\]
Since $\operatorname{char}(\mathbb{Q})=0$, we have $P'(\alpha)\ne 0$, whence $D(\alpha)=0$.

Thus, to prescribe nonzero values of a $\mathbb{Q}$-derivation, one must work with \emph{algebraic independence} rather than $\mathbb{Q}$-linear independence. A subset $\mathcal{B}\subset\mathbb{R}$ is called \emph{algebraically independent over $\mathbb{Q}$} if no nonzero polynomial $Q(X_{1},\ldots,X_{s})\in\mathbb{Q}[X_{1},\ldots,X_{s}]$ vanishes at any finite tuple $(b_{1},\ldots,b_{s})$ of distinct elements of $\mathcal{B}$. A maximal algebraically independent subset $\mathcal{B}\subset\mathbb{R}$ over $\mathbb{Q}$ is a \emph{transcendence basis} of $\mathbb{R}$ over $\mathbb{Q}$ (see, e.g., \cite{Lang}). While Hamel bases decompose $\mathbb{R}$ via $\mathbb{Q}$-linear combinations, a transcendence basis $\mathcal{B}$ generates a purely transcendental subfield $\mathbb{Q}(\mathcal{B})\subset\mathbb{R}$ over which $\mathbb{R}$ is algebraic; any algebraically independent set over $\mathbb{Q}$ can be extended to such a basis $\mathcal{B}$.

\begin{lemma}
Let $t_{1},\ldots,t_{r}\in\mathbb{R}$ be algebraically independent over $\mathbb{Q}$, and let $d_{1},\ldots,d_{r}\in\mathbb{R}$ be arbitrary prescribed real numbers. Then there exists a $\mathbb{Q}$-derivation $D:\mathbb{R}\to\mathbb{R}$ such that
\[
D(t_{i}) = d_{i} \qquad \text{for all } i=1,\ldots,r.
\]
\end{lemma}

\begin{proof}
Since $\{t_{1},\ldots,t_{r}\}$ is algebraically independent over $\mathbb{Q}$, it can be extended to a transcendence basis $\mathcal{B}$ of $\mathbb{R}$ over $\mathbb{Q}$ (see, e.g., \cite{Lang}). Define $D_{0}:\mathcal{B}\to\mathbb{R}$ by setting $D_{0}(t_{i}):=d_{i}$ for $i=1,\ldots,r$ and $D_{0}(b):=0$ for all $b\in\mathcal{B}\setminus\{t_{1},\ldots,t_{r}\}$.

Let $K:=\mathbb{Q}(\mathcal{B})$ be the subfield generated by $\mathcal{B}$ over $\mathbb{Q}$. Every element $u\in K$ can be expressed as a rational function $R(b_{1},\ldots,b_{s})$ with rational coefficients in finitely many distinct elements $b_{1},\ldots,b_{s}\in\mathcal{B}$. Setting
\[
D_{K}(u) := \sum_{j=1}^{s} \frac{\partial R}{\partial b_{j}}(b_{1},\ldots,b_{s})\,D_{0}(b_{j})
\]
is independent of the rational representation by the algebraic independence of $\mathcal{B}$ over $\mathbb{Q}$, and defines a $\mathbb{Q}$-derivation $D_{K}:K\to\mathbb{R}$ extending $D_{0}$.

Finally, $\mathbb{R}$ is an algebraic extension of $K$. Since $\operatorname{char}(K)=0$, every algebraic extension of $K$ is separable, so $D_{K}$ extends to a derivation $D:\mathbb{R}\to\mathbb{R}$: for any $\alpha\in\mathbb{R}$ with minimal polynomial $Q(t)=\sum_{j=0}^{n}a_{j}t^{j}\in K[t]$, the product rule gives $Q'(\alpha)\ne 0$ and uniquely determines
\[
D(\alpha) = -\frac{\sum_{j=0}^{n}D_{K}(a_{j})\alpha^{j}}{Q'(\alpha)}.
\]
By construction, $D$ is $\mathbb{Q}$-linear and satisfies $D(t_{i})=d_{i}$ for each $i=1,\ldots,r$.
\end{proof}

\section{The Counterexample}

In this section, we construct an explicit counterexample showing that a polynomial representable as a sum of arbitrarily behaved ridge functions along given directions need not admit a representation as a sum of smooth ridge functions along those same directions. As explained in the Introduction, this proves that the polynomial remainder in the decomposition up to a polynomial cannot be eliminated in general, and thereby resolves the smoothness problem posed by Buhmann and Pinkus and by Pinkus in the negative.

Consider $\mathbb{R}^{3}$ with coordinates $x=(x_{1},x_{2},x_{3})$, and select seven distinct real numbers $t_{1},\ldots,t_{7}\in\mathbb{R}$ that are algebraically independent over $\mathbb{Q}$ (for instance, from a transcendence basis of $\mathbb{R}$ over $\mathbb{Q}$). Define seven pairwise linearly independent directions $a^{1},\ldots,a^{7}\in\mathbb{R}^{3}$ by
\[
a^{k} = (1,\, t_{k},\, t_{k}^{2}), \qquad k=1,\ldots,7.
\]
Geometrically, all these directions lie on the quadratic cone in $\mathbb{R}^{3}$ parameterized by $\gamma(t)=(1,t,t^{2})$ for $t\in\mathbb{R}$ (given implicitly by $x_{1}x_{3}=x_{2}^{2}$). Along each direction $a^{k}$, the inner product with $x=(x_{1},x_{2},x_{3})$ is
\[
a^{k}\cdot x = x_{1} + t_{k}x_{2} + t_{k}^{2}x_{3}.
\]

We take as our target polynomial the homogeneous quadratic polynomial
\[
P(x) = x_{2}^{2}.
\]
Here $\deg P = 2$, which is strictly smaller than the number of directions $m=7$ (and also below the bound $m-1=6$ in the general decomposition up to a polynomial). Note why constant (degree-$0$) and linear (degree-$1$) polynomials need not be considered separately: since $t_{1},\ldots,t_{7}$ are distinct, any three of the vectors $a^{1},\ldots,a^{7}$ form a Vandermonde basis of $\mathbb{R}^{3}$, so every affine function $L(x)=c_{0}+c_{1}x_{1}+c_{2}x_{2}+c_{3}x_{3}$ can be expressed as a linear combination of $a^{1}\cdot x, a^{2}\cdot x, a^{3}\cdot x$ and is therefore already a sum of smooth ridge functions. Thus, degree-$0$ and degree-$1$ terms cannot produce an obstruction, leaving $P(x)=x_{2}^{2}$ as the essential quadratic term.

We first prove that $P(x)=x_{2}^{2}$ can be written as a sum of seven ridge functions along $a^{1},\ldots,a^{7}$ using nowhere continuous univariate functions $h_{k}:\mathbb{R}\to\mathbb{R}$. Because $t_{1},\ldots,t_{7}$ are algebraically independent over $\mathbb{Q}$, none of them is algebraic, so $t_{k}\ne 0$ for every $k=1,\ldots,7$. By Lemma~2.1, there exists a $\mathbb{Q}$-derivation $D:\mathbb{R}\to\mathbb{R}$ satisfying
\[
D(t_{k}) = \frac{1}{t_{k}} \qquad \text{for all } k=1,\ldots,7.
\]
In particular, $D(t_{k}^{2}) = 2t_{k}D(t_{k}) = 2$, so $D$ lowers the degree of $t_{k}^{m}$ by $2$ ($D(t_{k}^{m})=mt_{k}^{m-2}$). Evaluating $D$ at $u_{k}:=a^{k}\cdot x = x_{1}+t_{k}x_{2}+t_{k}^{2}x_{3}$ via additivity and the Leibniz rule gives, for every $x=(x_{1},x_{2},x_{3})\in\mathbb{R}^{3}$,
\begin{align*}
D(u_{k}) &= D(x_{1}) + D(t_{k})x_{2} + t_{k}D(x_{2}) + D(t_{k}^{2})x_{3} + t_{k}^{2}D(x_{3}) \\
&= t_{k}^{-1}x_{2} + \bigl(D(x_{1})+2x_{3}\bigr) + t_{k}D(x_{2}) + t_{k}^{2}D(x_{3}).
\end{align*}
Squaring both sides yields a Laurent polynomial in $t_{k}$ with powers ranging from $-2$ to $4$:
\[
\bigl(D(u_{k})\bigr)^{2} = x_{2}^{2}\,t_{k}^{-2} + \sum_{r=1}^{6} c_{r}(x)\,t_{k}^{r-2},
\]
where the coefficients $c_{1}(x),\ldots,c_{6}(x)\in\mathbb{R}$ depend on $x$ (via $x_{1},x_{2},x_{3}$ and $D(x_{1}),D(x_{2}),D(x_{3})$) but are independent of $k$.

Next, for each $k=1,\ldots,7$, introduce the Lagrange weight at $0$ associated with the distinct nodes $t_{1},\ldots,t_{7}$:
\[
w_{k} := \prod_{j\ne k} \frac{t_{j}}{t_{j}-t_{k}}.
\]
For any polynomial $Q(t)$ of degree at most $6$, the Lagrange interpolation formula evaluated at $t=0$ gives $Q(0)=\sum_{k=1}^{7} w_{k}Q(t_{k})$. Applying this to the monomials $Q(t)=t^{r}$ ($0\le r\le 6$) yields the moment identities
\[
\sum_{k=1}^{7} w_{k}\,t_{k}^{r} = \begin{cases} 1, & r=0, \\ 0, & 1\le r\le 6. \end{cases}
\]

Now define the univariate functions $h_{k}:\mathbb{R}\to\mathbb{R}$ ($k=1,\ldots,7$) explicitly by
\[
h_{k}(u) := w_{k}\,t_{k}^{2}\,\bigl(D(u)\bigr)^{2} \qquad \text{for } u\in\mathbb{R}.
\]
Because $D$ is a non-trivial $\mathbb{Q}$-derivation and $w_{k}t_{k}^{2}\ne 0$, each $h_{k}$ is nowhere continuous on $\mathbb{R}$. Substituting $u=u_{k}=a^{k}\cdot x$ and summing over $k=1,\ldots,7$, we obtain for all $x\in\mathbb{R}^{3}$:
\[
\sum_{k=1}^{7} h_{k}(a^{k}\cdot x) = \sum_{k=1}^{7} w_{k}\,t_{k}^{2}\,\bigl(D(u_{k})\bigr)^{2} = x_{2}^{2}\sum_{k=1}^{7} w_{k} + \sum_{r=1}^{6} c_{r}(x)\sum_{k=1}^{7} w_{k}\,t_{k}^{r} = x_{2}^{2}.
\]
Thus $P(x)=x_{2}^{2}$ admits an exact representation as a sum of seven ridge functions along $a^{1},\ldots,a^{7}$.

On the other hand, suppose for contradiction that $P(x)=x_{2}^{2}$ admits a representation as a sum of smooth ridge functions $\sum_{k=1}^{7} g_{k}(a^{k}\cdot x)$. As noted in the Introduction, since $P$ is a polynomial of degree $2$, the smooth profiles $g_{1},\ldots,g_{7}$ may be taken to be polynomials of degree at most $2$, say $g_{k}(u)=\alpha_{k}u^{2}+\beta_{k}u+\gamma_{k}$ ($\alpha_{k},\beta_{k},\gamma_{k}\in\mathbb{R}$). Comparing the homogeneous quadratic parts on both sides of
\[
x_{2}^{2} = \sum_{k=1}^{7} g_{k}(x_{1}+t_{k}x_{2}+t_{k}^{2}x_{3})
\]
gives
\[
x_{2}^{2} = \sum_{k=1}^{7} \alpha_{k}(x_{1}+t_{k}x_{2}+t_{k}^{2}x_{3})^{2}.
\]
Equating the coefficients of $x_{1}x_{3}$ and $x_{2}^{2}$ yields
\[
2\sum_{k=1}^{7} \alpha_{k}t_{k}^{2} = 0 \qquad \text{and} \qquad \sum_{k=1}^{7} \alpha_{k}t_{k}^{2} = 1,
\]
a contradiction. Therefore, no smooth functions $g_{1},\ldots,g_{7}$ can represent $P(x)=x_{2}^{2}$ along the directions $a^{1},\ldots,a^{7}$.

\end{document}